\documentclass[11pt,letterpaper]{article}
\usepackage[left=1in,top=74bp,textwidth=6.65in,textheight=8.7in]{geometry}
\usepackage{amsmath,amsthm,amssymb,mathtools}
\usepackage{enumitem,needspace,tikz,microtype}
\ifdefined\pdfglyphtounicode
  \InputIfFileExists{glyphtounicode-cmex.tex}{}{}
\fi
\usepackage[unicode,hidelinks,bookmarksnumbered]{hyperref}
\hypersetup{pdftitle={Exact codegree Tur\'an densities of zycles},
  pdfauthor={Shuaichao Wang and Yisai Xue}}
\setlist[enumerate]{label=\textup{(\roman*)},nosep}
\newtheorem{theorem}{Theorem}[section]
\newtheorem{lemma}[theorem]{Lemma}
\newtheorem{claim}[theorem]{Claim}
\newtheorem{construction}[theorem]{Construction}
\newtheorem{proposition}[theorem]{Proposition}
\newtheorem{corollary}[theorem]{Corollary}
\newtheorem*{citedproposition}{Proposition}
\newtheorem*{citedtheorem}{Theorem}
\numberwithin{equation}{section}
\DeclareMathOperator{\ex}{ex}
\DeclareMathOperator{\lcm}{lcm}

\newcommand{\dd}{\,\mathrm{d}}
\newcommand{\parthead}[1]{\par\smallskip\noindent\textit{#1}\quad}
\definecolor{edgeblue}{rgb}{0,.192,.288}
\definecolor{edgeorange}{rgb}{.76,.304,0}
\definecolor{edgered}{rgb}{.68,.2652,0}
\title{\vspace{-10bp}Exact codegree Tur\'an densities of zycles}
\author{Shuaichao Wang\thanks{Faculty of Mathematics and Statistics, Central China Normal University, Wuhan 430079, PR China.\newline\href{mailto:shuaichao@ccnu.edu.cn}{\texttt{shuaichao@ccnu.edu.cn}}.}
\and Yisai Xue\thanks{School of Mathematics and Statistics, Ningbo University, Ningbo, China. \href{mailto:xueyisai@nbu.edu.cn}{\texttt{xueyisai@nbu.edu.cn}}.}}
\date{}
\begin{document}
\begingroup
\makeatletter
\renewcommand{\@fnsymbol}[1]{\ensuremath{\ifcase#1\or *\or \dagger\else\ddagger\fi}}
\makeatother
\maketitle
\endgroup
\vspace{-29bp}

\begin{abstract}
The $3$-uniform zycle $Z_\ell$ consists of $\ell$ disjoint pairs of vertices arranged in cyclic order.
Each pair forms an edge with each vertex of the next pair.
Let $\gamma(Z_\ell)$ denote its codegree Tur\'an density. We prove that for every integer $\ell\ge4$,
\[
  \gamma(Z_\ell)=\frac{1}{\phi(\ell)},\qquad\text{where}\qquad
  \phi(\ell)=\min\{j\ge3:j\nmid\ell\}.
\]
For the lower bound we construct a $3$-graph with $q=\phi(\ell)$ parts in which every
zycle has length divisible by $q$. For the upper bound we transfer the minimum codegree
condition to an oriented graph of large minimum outdegree with no closed directed walk of length $\ell$.
\end{abstract}

\section{Introduction}\label{sec:intro}

Let $H$ be a $3$-uniform hypergraph, or a $3$-graph for short. The \emph{neighbourhood} of a pair $P$ of
vertices of $H$ is the set $N_H(P)$ of all vertices $v$ for which $P\cup\{v\}$ is an edge of $H$. The
\emph{codegree} of $P$ is $|N_H(P)|$. The least such value is the \emph{minimum
codegree} $\delta_2(H)$. For a $3$-graph $F$ with an edge, the \emph{codegree Tur\'an number} $\ex_2(n,F)$ is
the largest $\delta_2(H)$ among $F$-free $3$-graphs $H$ of order $n\ge2$.

\begin{citedproposition}[Mubayi and Zhao~{\cite[Proposition~1.2]{MZ}}]
For every $3$-graph $F$ with at least one edge, the sequence $\ex_2(n,F)/n$ converges as $n\to\infty$.
\end{citedproposition}

For such $F$, the \emph{codegree Tur\'an density} is
\[
 \gamma(F)=\lim_{n\to\infty}\frac{\ex_2(n,F)}{n}.
\]

Determining $\gamma(F)$ is difficult even for small $3$-graphs. For the complete $3$-graph $K_4^{(3)}$ on
four vertices, the conjecture of Czygrinow and Nagle~\cite{CN} that $\gamma(K_4^{(3)})=1/2$ remains open.
For $K_4^{(3)-}$, obtained by deleting one edge, Falgas-Ravry, Pikhurko, Vaughan and Volec~\cite{FPVV}
proved Nagle's conjecture that $\gamma(K_4^{(3)-})=1/4$. Let $F_{3,2}$ be the $3$-graph on $[5]$ with edge
set $\{123,124,125,345\}$, where $ijk$ denotes $\{i,j,k\}$. Marchant~\cite{Marchant} proved that
$\gamma(F_{3,2})=1/3$. Falgas-Ravry, Marchant, Pikhurko and Vaughan~\cite{FMPV} subsequently determined
$\ex_2(n,F_{3,2})$ for all sufficiently large $n$. See also~\cite{KZ} on projective
geometries, \cite{DLLWY,KPSS,YFC} on $3$-graphs with vanishing codegree Tur\'an density
and~\cite{DGHH,MaC11,PSSMinus,PSSCycles} on tight cycles and their subgraphs.

\begin{figure}[htbp]
\centering
\begin{tikzpicture}[x=1bp,y=-1bp,line join=round,
  blueface/.style={draw=edgeblue,fill=edgeblue,fill opacity=.11,line width=.7pt},
  orangeface/.style={draw=edgeorange,fill=edgeorange,fill opacity=.11,line width=.7pt,dashed}]
  \path[blueface] (-177.857,24.773) -- (-177.857,89.971) -- (-110.959,24.773) -- cycle;
  \path[blueface] (-110.959,24.773) -- (-110.959,89.971) -- (-177.857,24.773) -- cycle;
  \path[orangeface] (-179.849,24.773) -- (-179.849,89.971) -- (-112.951,89.971) -- cycle;
  \path[orangeface] (-112.951,24.773) -- (-112.951,89.971) -- (-179.849,89.971) -- cycle;
  \fill (-178.853,24.773) circle[radius=1.694bp];
  \fill (-178.853,89.971) circle[radius=1.694bp];
  \fill (-111.955,24.773) circle[radius=1.694bp];
  \fill (-111.955,89.971) circle[radius=1.694bp];
  \path[blueface] (-2.674,17.120) -- (-2.674,39.797) -- (39.536,91.955) -- cycle;
  \path[blueface] (39.038,92.818) -- (19.399,81.479) -- (-46.876,91.955) -- cycle;
  \path[blueface] (-47.374,91.092) -- (-27.735,79.753) -- (-3.670,17.120) -- cycle;
  \path[orangeface] (-4.666,17.120) -- (-4.666,39.797) -- (19.897,80.616) -- cycle;
  \path[orangeface] (40.034,91.092) -- (20.396,79.753) -- (-27.237,80.616) -- cycle;
  \path[orangeface] (-46.378,92.818) -- (-26.739,81.479) -- (-3.670,39.797) -- cycle;
  \fill (-3.670,17.120) circle[radius=1.694bp];
  \fill (-3.670,39.797) circle[radius=1.694bp];
  \fill (39.536,91.955) circle[radius=1.694bp];
  \fill (19.897,80.616) circle[radius=1.694bp];
  \fill (-46.876,91.955) circle[radius=1.694bp];
  \fill (-27.237,80.616) circle[radius=1.694bp];
  \path[blueface] (139.060,15.135) -- (139.060,33.844) -- (180.301,57.372) -- cycle;
  \path[blueface] (180.301,58.368) -- (161.592,58.368) -- (138.064,99.609) -- cycle;
  \path[blueface] (137.068,99.609) -- (137.068,80.900) -- (95.827,57.372) -- cycle;
  \path[blueface] (95.827,56.376) -- (114.536,56.376) -- (138.064,15.135) -- cycle;
  \path[orangeface] (137.068,15.135) -- (137.068,33.844) -- (161.592,57.372) -- cycle;
  \path[orangeface] (180.301,56.376) -- (161.592,56.376) -- (138.064,80.900) -- cycle;
  \path[orangeface] (139.060,99.609) -- (139.060,80.900) -- (114.536,57.372) -- cycle;
  \path[orangeface] (95.827,58.368) -- (114.536,58.368) -- (138.064,33.844) -- cycle;
  \fill (138.064,15.135) circle[radius=1.694bp];
  \fill (138.064,33.844) circle[radius=1.694bp];
  \fill (180.301,57.372) circle[radius=1.694bp];
  \fill (161.592,57.372) circle[radius=1.694bp];
  \fill (138.064,99.609) circle[radius=1.694bp];
  \fill (138.064,80.900) circle[radius=1.694bp];
  \fill (95.827,57.372) circle[radius=1.694bp];
  \fill (114.536,57.372) circle[radius=1.694bp];
  \node[anchor=base west,inner sep=0pt,outer sep=0pt,font=\small] at (-183.934,17.452) {$x_0$};
  \node[anchor=base west,inner sep=0pt,outer sep=0pt,font=\small] at (-183.529,100.087) {$y_0$};
  \node[anchor=base west,inner sep=0pt,outer sep=0pt,font=\small] at (-117.037,17.452) {$x_1$};
  \node[anchor=base west,inner sep=0pt,outer sep=0pt,font=\small] at (-116.632,100.087) {$y_1$};
  \node[anchor=base west,inner sep=0pt,outer sep=0pt,font=\normalsize] at (-169.400,124.800) {$Z_2\cong K_4^{(3)}$};
  \node[anchor=base west,inner sep=0pt,outer sep=0pt,font=\small] at (-8.753,9.163) {$x_0$};
  \node[anchor=base west,inner sep=0pt,outer sep=0pt,font=\small] at (-8.348,55.997) {$y_0$};
  \node[anchor=base west,inner sep=0pt,outer sep=0pt,font=\small] at (42.554,98.029) {$x_1$};
  \node[anchor=base west,inner sep=0pt,outer sep=0pt,font=\small] at (2.207,74.280) {$y_1$};
  \node[anchor=base west,inner sep=0pt,outer sep=0pt,font=\small] at (-60.059,98.029) {$x_2$};
  \node[anchor=base west,inner sep=0pt,outer sep=0pt,font=\small] at (-18.904,74.280) {$y_2$};
  \node[anchor=base west,inner sep=0pt,outer sep=0pt,font=\normalsize] at (-9.800,124.800) {$Z_3$};
  \node[anchor=base west,inner sep=0pt,outer sep=0pt,font=\small] at (132.979,7.179) {$x_0$};
  \node[anchor=base west,inner sep=0pt,outer sep=0pt,font=\small] at (133.384,46.359) {$y_0$};
  \node[anchor=base west,inner sep=0pt,outer sep=0pt,font=\small] at (184.570,58.769) {$x_1$};
  \node[anchor=base west,inner sep=0pt,outer sep=0pt,font=\small] at (145.573,58.548) {$y_1$};
  \node[anchor=base west,inner sep=0pt,outer sep=0pt,font=\small] at (132.979,110.360) {$x_2$};
  \node[anchor=base west,inner sep=0pt,outer sep=0pt,font=\small] at (133.384,70.737) {$y_2$};
  \node[anchor=base west,inner sep=0pt,outer sep=0pt,font=\small] at (81.389,58.769) {$x_3$};
  \node[anchor=base west,inner sep=0pt,outer sep=0pt,font=\small] at (121.195,58.548) {$y_3$};
  \node[anchor=base west,inner sep=0pt,outer sep=0pt,font=\normalsize] at (132.000,124.800) {$Z_4$};
\end{tikzpicture}
\caption{The zycles $Z_2$, $Z_3$ and $Z_4$. The solid blue and dashed orange triangles represent the edges $P_i\cup\{x_{i+1}\}$ and $P_i\cup\{y_{i+1}\}$, respectively, where $P_i=\{x_i,y_i\}$ and indices are taken modulo $\ell$. Only the black dots represent vertices.}
\label{fig:zycles}
\end{figure}
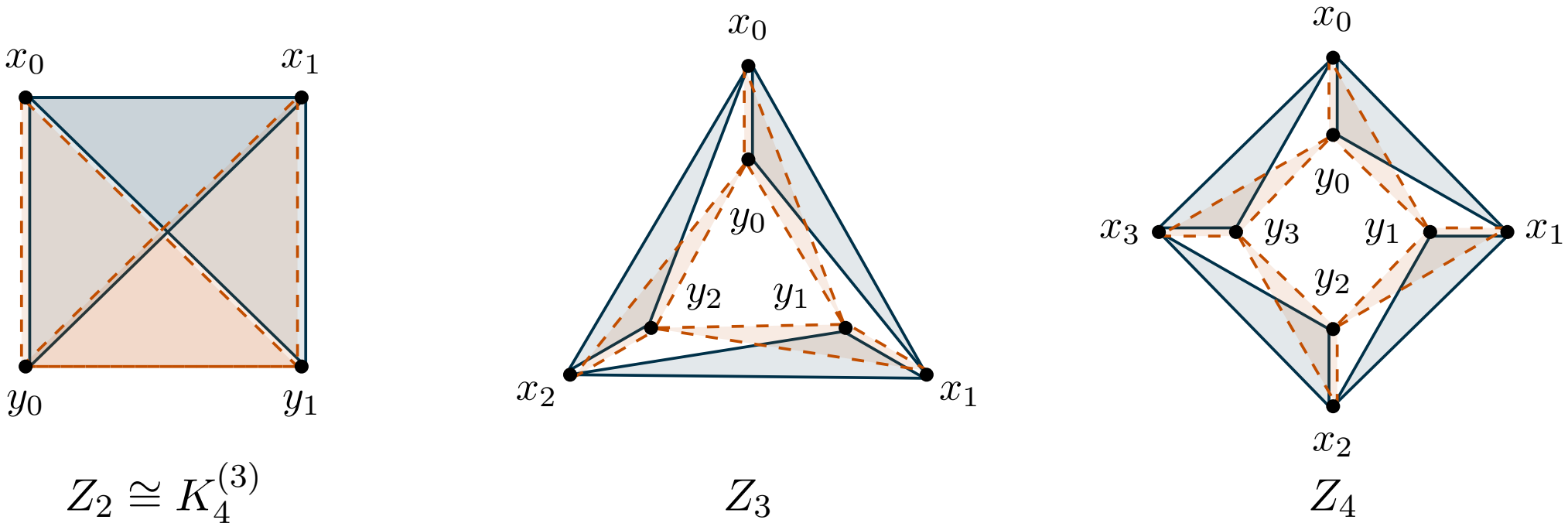

We study the family of \emph{zycles}, the smallest of which is $K_4^{(3)}$. For $\ell\ge2$, let
$P_i=\{x_i,y_i\}$, $i\in\mathbb Z/\ell\mathbb Z$, be $\ell$ disjoint pairs. The zycle $Z_\ell$ has vertex
set $\bigcup_{i\in\mathbb Z/\ell\mathbb Z}P_i$ and edge set
\[
 E(Z_\ell)=\bigl\{P_i\cup\{x_{i+1}\},\,P_i\cup\{y_{i+1}\}:i\in\mathbb Z/\ell\mathbb Z\bigr\}.
\]
Thus a copy of $Z_\ell$ in $H$ consists of $\ell$ disjoint pairs in cyclic order with $P_{i+1}\subseteq
N_H(P_i)$ for every $i$, where indices are taken modulo $\ell$. Figure~\ref{fig:zycles} shows $Z_2\cong
K_4^{(3)}$, $Z_3$ and $Z_4$.

DeBiasio and Jiang~\cite[Definition~2.5 and Problem~1]{DJ} called the
$3$-graph $Z_\ell$ on $2\ell$ vertices a \emph{ring} and asked for the
ordinary or codegree Tur\'an density of each fixed ring. Piga and
Sch\"ulke~\cite[Definition~1.3 and Theorem~1.4]{PS} introduced the term \emph{zycle} and proved that for
every $\varepsilon>0$ there is an $\ell\ge3$ with $0<\gamma(Z_\ell)<\varepsilon$. Thus zero is an
accumulation point of the set of codegree Tur\'an densities of $3$-graphs.

Piga and Sch\"ulke~\cite[Proposition~4.1]{PS} also proved that $\gamma(Z_\ell)\le1/2$ for every
$\ell\ge3$ and asked whether equality ever holds. For $\ell\ge3$, their cyclic constructions in~\cite[Section~4]{PS} give
\[
 \gamma(Z_\ell)\ge\frac13\ \text{if }3\nmid\ell,\qquad
 \gamma(Z_\ell)\ge\frac14\ \text{if }4\nmid\ell.
\]
For even $\ell\ge8$, the first author~\cite[Theorem~1.1]{WangCodegree} proved that
$\gamma(Z_\ell)\le1/3$, with equality if $3\nmid\ell$.

In both constructions of Piga and Sch\"ulke, the number of parts divides the length of every zycle.
We extend these constructions to $q$ parts for all $q\ge3$, giving $\gamma(Z_\ell)\ge1/q$
whenever $q\nmid\ell$. For $\ell\ge4$ we prove that equality holds for the least such $q$.

\begin{theorem}\label{thm:main}
For every integer $\ell\ge4$, we have
\[
 \gamma(Z_\ell)=\frac{1}{\phi(\ell)},\qquad\text{where}\qquad
 \phi(\ell)=\min\{j\ge3:j\nmid\ell\}.
\]
\end{theorem}

In particular, $\gamma(Z_4)=1/3$ and $\gamma(Z_6)=1/4$, answering Problem~5.1 in~\cite{WangCodegree}. For
odd $\ell\ge5$, the density is $1/3$ if $3\nmid\ell$ and $1/4$ otherwise. For even multiples of three it
can be smaller, as illustrated by $\gamma(Z_{12})=1/5$ and $\gamma(Z_{60})=1/7$. Thus
Theorem~\ref{thm:main} settles Problem~5.2 in~\cite{WangCodegree} except for $\ell=3$.

Kelly, K\"uhn and Osthus~\cite[Section~1.2]{KKO} observed that $\phi(\ell)$ is a prime power.
We include the short argument in the proof of the following corollary.

\begin{corollary}\label{cor:powers}
We have
\[
 \bigl\{\gamma(Z_\ell):\ell\ge4\bigr\}
 =\bigl\{1/q:q\ge3\text{ is a prime power}\bigr\}.
\]
Moreover, each of these values is attained for infinitely many even integers $\ell$.
\end{corollary}
\begin{proof}
By Theorem~\ref{thm:main}, it suffices to determine the possible values of $q=\phi(\ell)$. If $q$ is not a
prime power, then $q\ge6$ and we can write $q=ab$ with $1<a,b<q$ and $\gcd(a,b)=1$. By the definition of
$q$, every integer from $3$ to $q-1$ divides $\ell$. In particular, $4\mid\ell$, so $2\mid\ell$ as well.
Thus both $a$ and $b$ divide $\ell$, whence $q\mid\ell$, a contradiction.

Conversely, let $q=p^r\ge3$ be a prime power and let $L=\lcm(1,\ldots,q-1)$. The exponent of $p$ in $L$
is at most $r-1$, since no integer from $1$ to $q-1$ is divisible by $p^r$. For any integer $m\ge2$ with
$p\nmid m$, set $\ell=mL$. Then every positive integer less than $q$ divides $\ell$, but $q$ does not.
Thus $\phi(\ell)=q$. Since $L$ is even, this gives infinitely many even lengths $\ell\ge4$.
\end{proof}

Gao, Pikhurko, Rong and Sun~\cite[Conjecture~1.2]{GPRS} conjectured, in particular, that every rational
number in $[0,1)$ is the codegree Tur\'an density of a single $3$-graph. The following theorem covers $1/2$.

\begin{citedtheorem}[Mubayi~\cite{MubayiFano}]
The Fano plane $\mathbb F$ satisfies $\gamma(\mathbb F)=1/2$.
\end{citedtheorem}

Mubayi's theorem and Corollary~\ref{cor:powers} verify the conjecture for reciprocals of prime powers.

\paragraph{Our approach.}
Fix $\ell\ge4$ and let $q=\phi(\ell)$. The directed $q$-cycle appears in both bounds.
In Section~\ref{sec:main-proof} we construct a $3$-graph in which the pairs of every zycle
follow the cyclic order of the $q$ parts. For the upper bound we show in
Section~\ref{sec:transfer} that for each $0<c<\gamma(Z_\ell)$ there is an oriented graph
with minimum outdegree at least $c$ times its order and no closed directed walk
of length $\ell$. In Section~\ref{sec:cycles} we prove that among oriented graphs
with no such walk, the directed $q$-cycle maximises the ratio of minimum
outdegree to order. This gives the upper bound $1/q$.

Excluding opposite arcs is essential for odd $\ell$. Indeed, replacing
each edge of $K_{m,m}$ by both arcs gives a digraph of minimum outdegree
$m$ with no odd closed directed walk.

For $\ell=3$ we obtain $1/4\le\gamma(Z_3)\le0.3465$ in
Section~\ref{sec:remarks}. In particular, $\gamma(Z_\ell)<1/2$ for every
$\ell\ge3$, answering the question of Piga and Sch\"ulke.
Determining $\gamma(Z_3)$ is their Problem~4.2 in~\cite{PS}.

\section{Proof of Theorem~\ref{thm:main}}\label{sec:main-proof}

\subsection{A cyclic construction}\label{sec:construction}

We extend the cyclic constructions of Piga and Sch\"ulke~\cite[Section~4]{PS} from three and four parts
to an arbitrary number $q\ge3$ of parts. Each pair within a part has the next part as its neighbourhood.
The difficulty is to give pairs joining nonconsecutive parts large codegree while ensuring that every
zycle follows the cyclic order.

\Needspace{9\baselineskip}
\begin{construction}\label{con:cyclic}
Let $q\ge3$ and $n\ge2q$ be integers. Partition an $n$-vertex set into $q$ parts $V_0,\ldots,V_{q-1}$
whose sizes differ by at most one. Assign colour $i$ to each vertex of $V_i$ and form the $3$-graph
$H_q(n)$ as follows.
\begin{enumerate}
\item For each $i$, take all triples with two vertices in $V_i$ and one in $V_{i+1}$, with indices taken modulo $q$.
\item For $q\ge4$, also take all triples with one vertex in each of $V_{2h}$, $V_{2h+1}$ and $V_j$, where
the integers $h,j$ satisfy $h\ge0$ and $2h+1<j<q$.
\end{enumerate}
\end{construction}

\begin{figure}[htbp]
\centering
\begin{tikzpicture}[x=1bp,y=-1bp,line join=round,
  setnode/.style={draw=black!48,fill=black!3,line width=.45pt},
  blueface/.style={draw=edgeblue,fill=edgeblue,fill opacity=.17,line width=.75pt},
  redface/.style={draw=edgered,fill=edgered,fill opacity=.15,line width=.7pt}]
  \path[setnode] (-157.575,27.817) circle[radius=9.638bp];
  \path[setnode] (-123.067,52.889) circle[radius=9.638bp];
  \path[setnode] (-136.248,93.455) circle[radius=9.638bp];
  \path[setnode] (-178.902,93.455) circle[radius=9.638bp];
  \path[setnode] (-192.083,52.889) circle[radius=9.638bp];
  \path[blueface] (-154.740,32.636) -- (-154.740,22.998) -- (-124.643,48.037) -- cycle;
  \path[blueface] (-126.774,57.074) -- (-117.608,54.096) -- (-132.121,90.456) -- cycle;
  \path[blueface] (-141.374,91.223) -- (-135.709,99.020) -- (-174.774,96.454) -- cycle;
  \path[blueface] (-178.363,87.891) -- (-184.028,95.688) -- (-193.660,57.741) -- cycle;
  \path[blueface] (-186.624,51.682) -- (-195.790,48.704) -- (-162.677,27.817) -- cycle;
  \fill (-154.740,32.636) circle[radius=1.743bp];
  \fill (-154.740,22.998) circle[radius=1.743bp];
  \fill (-162.677,27.817) circle[radius=1.743bp];
  \fill (-126.774,57.074) circle[radius=1.743bp];
  \fill (-117.608,54.096) circle[radius=1.743bp];
  \fill (-124.643,48.037) circle[radius=1.743bp];
  \fill (-141.374,91.223) circle[radius=1.743bp];
  \fill (-135.709,99.020) circle[radius=1.743bp];
  \fill (-132.121,90.456) circle[radius=1.743bp];
  \fill (-178.363,87.891) circle[radius=1.743bp];
  \fill (-184.028,95.688) circle[radius=1.743bp];
  \fill (-174.774,96.454) circle[radius=1.743bp];
  \fill (-186.624,51.682) circle[radius=1.743bp];
  \fill (-195.790,48.704) circle[radius=1.743bp];
  \fill (-193.660,57.741) circle[radius=1.743bp];
  \draw[black!28,line width=.48pt] (-48.440,31.786) -- (-17.706,54.115) -- (-29.446,90.244) -- (-67.434,90.244) -- (-79.174,54.115) -- cycle;
  \fill[black!35] (-48.440,31.786) circle[radius=1.395bp];
  \fill[black!35] (-17.706,54.115) circle[radius=1.395bp];
  \fill[black!35] (-29.446,90.244) circle[radius=1.395bp];
  \fill[black!35] (-67.434,90.244) circle[radius=1.395bp];
  \fill[black!35] (-79.174,54.115) circle[radius=1.395bp];
  \path[redface] (-48.440,31.786) -- (-17.706,54.115) -- (-29.446,90.244) -- cycle;
  \draw[edgered!97!black,line width=1.55pt] (-48.440,31.786) -- (-17.706,54.115);
  \fill (-48.440,31.786) circle[radius=1.743bp];
  \fill (-17.706,54.115) circle[radius=1.743bp];
  \fill (-29.446,90.244) circle[radius=1.743bp];
  \draw[black!28,line width=.48pt] (30.365,31.786) -- (61.099,54.115) -- (49.359,90.244) -- (11.371,90.244) -- (-0.369,54.115) -- cycle;
  \fill[black!35] (30.365,31.786) circle[radius=1.395bp];
  \fill[black!35] (61.099,54.115) circle[radius=1.395bp];
  \fill[black!35] (49.359,90.244) circle[radius=1.395bp];
  \fill[black!35] (11.371,90.244) circle[radius=1.395bp];
  \fill[black!35] (-0.369,54.115) circle[radius=1.395bp];
  \path[redface] (30.365,31.786) -- (61.099,54.115) -- (11.371,90.244) -- cycle;
  \draw[edgered!97!black,line width=1.55pt] (30.365,31.786) -- (61.099,54.115);
  \fill (30.365,31.786) circle[radius=1.743bp];
  \fill (61.099,54.115) circle[radius=1.743bp];
  \fill (11.371,90.244) circle[radius=1.743bp];
  \draw[black!28,line width=.48pt] (109.169,31.786) -- (139.903,54.115) -- (128.163,90.244) -- (90.175,90.244) -- (78.435,54.115) -- cycle;
  \fill[black!35] (109.169,31.786) circle[radius=1.395bp];
  \fill[black!35] (139.903,54.115) circle[radius=1.395bp];
  \fill[black!35] (128.163,90.244) circle[radius=1.395bp];
  \fill[black!35] (90.175,90.244) circle[radius=1.395bp];
  \fill[black!35] (78.435,54.115) circle[radius=1.395bp];
  \path[redface] (109.169,31.786) -- (139.903,54.115) -- (78.435,54.115) -- cycle;
  \draw[edgered!97!black,line width=1.55pt] (109.169,31.786) -- (139.903,54.115);
  \fill (109.169,31.786) circle[radius=1.743bp];
  \fill (139.903,54.115) circle[radius=1.743bp];
  \fill (78.435,54.115) circle[radius=1.743bp];
  \draw[black!28,line width=.48pt] (197.327,31.786) -- (228.061,54.115) -- (216.321,90.244) -- (178.333,90.244) -- (166.593,54.115) -- cycle;
  \fill[black!35] (197.327,31.786) circle[radius=1.395bp];
  \fill[black!35] (228.061,54.115) circle[radius=1.395bp];
  \fill[black!35] (216.321,90.244) circle[radius=1.395bp];
  \fill[black!35] (178.333,90.244) circle[radius=1.395bp];
  \fill[black!35] (166.593,54.115) circle[radius=1.395bp];
  \path[redface] (216.321,90.244) -- (178.333,90.244) -- (166.593,54.115) -- cycle;
  \draw[edgered!97!black,line width=1.55pt] (216.321,90.244) -- (178.333,90.244);
  \fill (216.321,90.244) circle[radius=1.743bp];
  \fill (178.333,90.244) circle[radius=1.743bp];
  \fill (166.593,54.115) circle[radius=1.743bp];
  \draw[black!45,line width=.45pt] (-79.905,113.991) -- (-79.905,116.826) -- (140.634,116.826) -- (140.634,113.991);
  \node[anchor=base west,inner sep=0pt,outer sep=0pt,font=\small] at (-162.715,11.765) {$V_0$};
  \node[anchor=base west,inner sep=0pt,outer sep=0pt,font=\small] at (-110.414,49.764) {$V_1$};
  \node[anchor=base west,inner sep=0pt,outer sep=0pt,font=\small] at (-130.392,111.247) {$V_2$};
  \node[anchor=base west,inner sep=0pt,outer sep=0pt,font=\small] at (-195.038,111.247) {$V_3$};
  \node[anchor=base west,inner sep=0pt,outer sep=0pt,font=\small] at (-215.016,49.764) {$V_4$};
  \node[anchor=base west,inner sep=0pt,outer sep=0pt,font=\small] at (-65.300,107.400) {$\{0,1,2\}$};
  \node[anchor=base west,inner sep=0pt,outer sep=0pt,font=\small] at (13.500,107.400) {$\{0,1,3\}$};
  \node[anchor=base west,inner sep=0pt,outer sep=0pt,font=\small] at (92.300,107.400) {$\{0,1,4\}$};
  \node[anchor=base west,inner sep=0pt,outer sep=0pt,font=\small] at (180.400,107.400) {$\{2,3,4\}$};
  \node[anchor=base west,inner sep=0pt,outer sep=0pt,font=\small] at (-162.800,127.000) {$\text{(i)}$};
  \node[anchor=base west,inner sep=0pt,outer sep=0pt,font=\small] at (10.100,127.000) {$\text{(ii)}\ h=0$};
  \node[anchor=base west,inner sep=0pt,outer sep=0pt,font=\small] at (177.000,127.000) {$\text{(ii)}\ h=1$};
\end{tikzpicture}
\caption{Each triangle represents one of the nine edge types in $H_5(n)$. The parts are ordered clockwise from $V_0$ at the top. In (ii), the thick side joins $V_{2h}$ and $V_{2h+1}$.}
\label{fig:construction}
\end{figure}
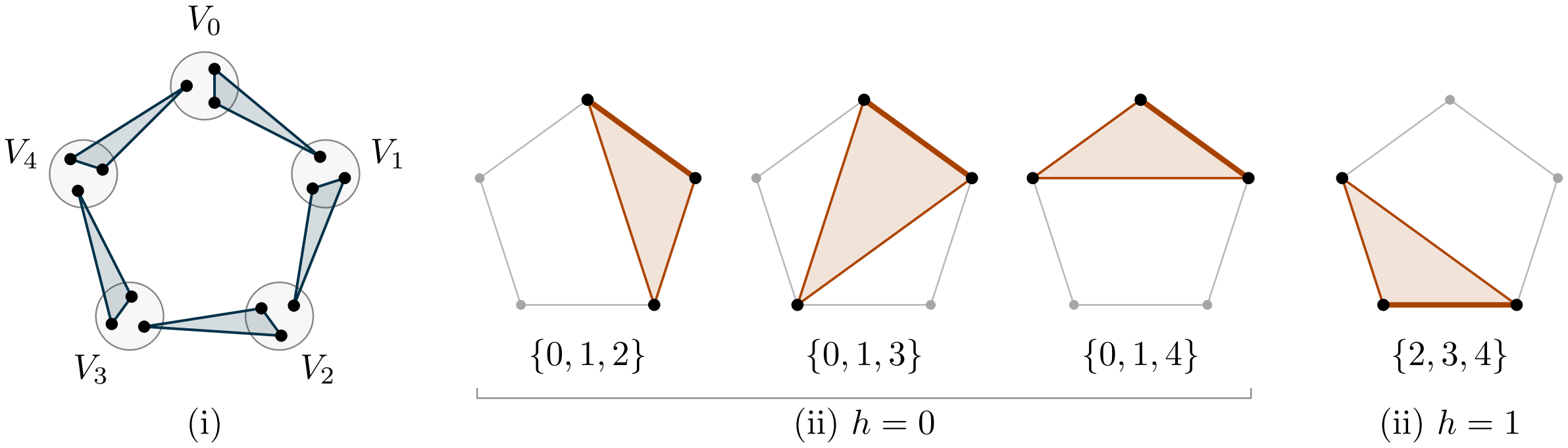

Figure~\ref{fig:construction} shows $H_5(n)$. To force a zycle to follow the cyclic order, it suffices
to find one of its pairs in a single part.

\begin{proposition}\label{prop:construction}
For every integer $\ell\ge3$, we have
\[
 \gamma(Z_\ell)\ge\frac{1}{\phi(\ell)},\qquad\text{where}\qquad
 \phi(\ell)=\min\{j\ge3:j\nmid\ell\}.
\]
\end{proposition}
\begin{proof}
Let $H=H_q(n)$. A pair in $V_i$ has neighbourhood $V_{i+1}$, and
a pair of colours $i,i+1$ has all but one vertex of $V_i$ in its
neighbourhood (indices modulo $q$). For colours $i<j$ that are not
cyclically consecutive, only (ii) applies. Since $j\ge i+2$, $j$
must be the largest colour, so the neighbourhood is exactly $V_{i+1}$
for even $i$ and $V_{i-1}$ for odd $i$. Thus
$\delta_2(H)\ge\lfloor n/q\rfloor-1$.

Suppose every pair $P_t$ of a zycle in $H$ meets two parts. Since
$P_{t+1}\subseteq N_H(P_t)$, each $N_H(P_t)$ meets at least two parts.
Thus (ii) is needed, so $q\ge4$ and each $P_t$ has cyclically consecutive colours.
The colours $\{0,q-1\}$ would force the nonconsecutive colours $\{1,q-1\}$ on $P_{t+1}$.

Write $\{i_t,i_t+1\}$ for the colours of $P_t$, with $0\le i_t\le q-2$.
If $i_t$ is odd, (i) and (ii) allow only colours $i_t-1,i_t$ in
$N_H(P_t)$, so $i_{t+1}=i_t-1$. If $i_t$ is even, every neighbour
has colour $i_t$ or at least $i_t+2$. Since $P_{t+1}$ has consecutive
colours in the linear order, $i_{t+1}\ge i_t+2$.
Each decrease is by one and ends at an even value, so the next step
increases the index by at least two. Thus $i_{t+2}\ge i_t+1$ for all $t$,
a contradiction when $i_t$ is maximal.

Thus some pair lies in a single part. Each subsequent pair lies in the next part,
so $q$ divides the length of the zycle. Taking $q=\phi(\ell)$ makes $H$ $Z_\ell$-free,
and letting $n\to\infty$ gives $\gamma(Z_\ell)\ge 1/q$.
\end{proof}

\subsection{Reduction to closed directed walks}\label{sec:reduction}

An \textit{oriented graph} $D$ has no loops and at most one arc between any two
vertices. Write $\delta^+(D)$ for its minimum outdegree and $W_s$ for a
closed directed walk of length $s$. Vertices and arcs may repeat.

As in the proof of Proposition~\ref{prop:construction}, each zycle in $H_q(n)$ traces
a closed walk on the directed $q$-cycle. For $q=\phi(\ell)$ this cycle has minimum
outdegree one and no $W_\ell$. The transfer in Section~\ref{sec:transfer} and the
outdegree bound in Section~\ref{sec:cycles} give the matching upper bound.

\begin{proof}[Proof of Theorem~\ref{thm:main}]
The lower bound follows from Proposition~\ref{prop:construction}.
Fix $0<c<\gamma(Z_\ell)$. By Theorem~\ref{thm:transfer}, there is a
nonempty oriented graph $D$ with no $W_\ell$ and $\delta^+(D)\ge c|V(D)|$.
Since $\ell\ge4$, Theorem~\ref{thm:directed-cycles} gives $c\le\frac{\delta^+(D)}{|V(D)|}\le\frac1{\phi(\ell)}$.
As $c<\gamma(Z_\ell)$ was arbitrary, the upper bound follows.
\end{proof}

\section{From minimum codegree to minimum outdegree}\label{sec:transfer}

\begin{theorem}\label{thm:transfer}
Fix an integer $\ell\ge3$ and $0<c<\gamma(Z_\ell)$. For every sufficiently
large $M$ there is an oriented graph $D$ on $M$ vertices with
$\delta^+(D)\ge cM$ and no $W_\ell$.
\end{theorem}

Consider the pair digraph used by DeBiasio and Jiang~\cite[proof of Theorem~2.10]{DJ}
and by the first author~\cite[Section~3]{WangCodegree}. Its vertices are the pairs
of an $n$-vertex $3$-graph $H$, with an arc from $P$ to $Q$ if $Q\subseteq N_H(P)$.
If $|N_H(P)|=dn$, the proportion of outneighbours of $P$ is only
$\binom{dn}{2}/\binom n2=d^2+o(1)$. To retain the proportion $d$, we represent
each vertex by a pair for its outgoing arcs and by a single vertex for its incoming arcs.

We seek the probability $F(x,y)$ of an arc from a vertex labelled $x$ to one labelled $y$.
We treat the finite-type case in Section~\ref{sec:limit}, construct $F$ by dyadic approximation
in Section~\ref{sec:probabilities} and sample the graph in Section~\ref{sec:sample}.

\subsection{The limit model and the finite-type case}\label{sec:limit}

Fix $\ell\ge3$ and $0<c<d<\gamma(Z_\ell)$. Give $\Omega=[0,1]$ Lebesgue measure
and its powers the product measure. Write $|S|$ for the measure of $S$.
Following Elek and Szegedy~\cite{ES} and Zhao~\cite{Zhao},
we call a measurable function $W\colon\Omega^6\to[0,1]$ a \textit{$3$-hypergraphon} if it is
invariant under simultaneous relabelling of the three vertices and their pairs.
In $W(a,b,y;u,v,w)$, the labels of $1,2,3$ are $a,b,y$ and those of $12,13,23$ are $u,v,w$,
respectively.

For a finite $3$-graph $J$, assign independent uniform labels in $\Omega$
to its vertices, unordered pairs and triples. A triple is present if its
own label is less than the value of $W$ on its vertex and pair labels.
Write $t(J,W)$ for the probability that every edge of $J$ is present.
Given all vertex and pair labels, the edge events are independent.

\Needspace{7\baselineskip}
\begin{theorem}[Fubini's theorem]\label{thm:fubini}
Let $(X,\mu)$ and $(Y,\nu)$ be probability spaces and let
$H\colon X\times Y\to\mathbb R$ be integrable. Then
\[
  \int_{X\times Y} H\dd(\mu\times\nu)
  = \int_X\left(\int_Y H(x,y)\dd\nu(y)\right)\dd\mu(x)
  = \int_Y\left(\int_X H(x,y)\dd\mu(x)\right)\dd\nu(y).
\]
The inner integrals exist almost everywhere and define integrable
functions of the remaining variable. In particular, if $H\ge0$
and the common value is zero, then
$\int_Y H(x,y)\dd\nu(y)=0$ for almost every $x\in X$.
\end{theorem}

\begin{citedproposition}[Standard measure-theoretic facts]
Let $r,s\ge1$ be integers.
\begin{enumerate}
\item Every bounded Lebesgue measurable function on $\Omega^r$ agrees almost
everywhere with a Borel function satisfying the same bounds.
\item If $f\colon\Omega^r\times\Omega^s\to\mathbb R$ is bounded and Borel,
then $x\mapsto\int_{\Omega^s} f(x,y)\dd y$ is Borel.
\item For every Lebesgue measurable set $E\subseteq\Omega^r$ and every
$\varepsilon>0$, there is a finite union $D$ of pairwise disjoint dyadic
boxes such that $|E\triangle D|<\varepsilon$.
\end{enumerate}
\end{citedproposition}

For a pair labelled $s=(a,b,u)$ define its neighbourhood function
and normalised codegree by
\[
  g_s(y)=\int_{\Omega^2}W(a,b,y;u,v,w)\dd v\dd w,
  \qquad q_s=q_s(W)=\int_\Omega g_s(y)\dd y.
\]
Thus $g_s(y)$ is the conditional probability that a vertex labelled $y$
lies in the neighbourhood of the pair, and $q_s$ is its average over $y$.
Both integrals are initially defined almost everywhere.

The following is the case of uniformity three and degree parameter two
of Pikhurko's theorem on minimum degree. His normalisation by $n-2$
in this case gives the same limit as division by $n$.

\begin{theorem}[Pikhurko~{\cite[Theorem~8]{Pikhurko}}]\label{thm:pikhurko}
For every $3$-graph $J$ with at least one edge,
\[
  \gamma(J)=\max\Bigl\{\operatorname*{ess\,inf}_{s\in\Omega^3}q_s(W):
  W\text{ is a }3\text{-hypergraphon with }t(J,W)=0\Bigr\}.
\]
\end{theorem}

By Theorem~\ref{thm:pikhurko}, fix $W$ with $t(Z_\ell,W)=0$ and
$q_s\ge\gamma(Z_\ell)>d$ for almost every $s\in\Omega^3$.
We take a $[0,1]$-valued Borel representative of $W$ and average it over
the six vertex permutations. This changes $W$ only on a null set.
Each edge sees six independent uniform coordinates, so this modification
preserves every $t(J,W)$ and, by Fubini's theorem, $q_s$ for almost every
$s$. We use this version throughout. Thus $g_{a,b,u}(y)$ is jointly Borel
and symmetric in $a,b$.

Suppose first that $W$ is constant on the product cells of finite
partitions of the vertex and pair label spaces into types of positive
measure. We may then evaluate $g$ and $q$ on types. For each vertex type $i$ of
measure $\lambda_i$, choose a pair-label type $u(i)$. Represent $i$ by two
distinct vertices of type $i$ whose pair label has type $u(i)$. The probability
that this pair forms an edge with a vertex of type $j$ is $p(i,j)=g_{i,i,u(i)}(j)$.

\begin{claim}\label{cl:finite}
The arc probabilities satisfy
\begin{enumerate}
\item $\sum_j\lambda_j p(i,j)\ge d$ for every $i$,
\item $\prod_{t=1}^\ell p(x_t,x_{t+1})=0$ for every sequence of vertex
types $x_1,\ldots,x_\ell$, where $x_{\ell+1}=x_1$,
\item $p(i,j)+p(j,i)\le1$ for all distinct $i,j$.
\end{enumerate}
\end{claim}
\begin{proof}
Since the type $(i,i,u(i))$ has positive measure, we have
$\sum_j\lambda_j p(i,j)=q_{i,i,u(i)}\ge d$, proving (i).

For (ii) and (iii), write $P_t=\{a_t,b_t\}$ for the pairs of $Z_\ell$,
with indices modulo $\ell$. In each case write $\Pr_{\mathcal T}$ for probability conditional on
the prescribed vertex and pair-label types, an event $\mathcal T$ of positive probability.
Let $E_t$ be the event that both triples from $P_t$ to $P_{t+1}$ are edges.
Since $W$ is constant on type cells and different steps use disjoint remaining labels,
the $E_t$ are independent under $\Pr_{\mathcal T}$. Thus
$\prod_t\Pr_{\mathcal T}(E_t)=\Pr_{\mathcal T}(\bigcap_t E_t)=0$ since $t(Z_\ell,W)=0$.

For (ii), give $P_t$ type $(x_t,x_t,u(x_t))$. The unordered position
pairs $\{t,t+1\}$ are distinct for $\ell\ge3$. Hence different steps
use disjoint cross-pair labels. Within a step the two triples also use
disjoint remaining labels, so $\Pr_{\mathcal T}(E_t)=p(x_t,x_{t+1})^2$. This proves (ii).

For (iii), give $a_ta_{t+1}$ and $b_tb_{t+1}$ types $(i,i,u(i))$ and $(j,j,u(j))$, respectively,
for every $t$. The two triples
\[
 \{a_t,a_{t+1},b_t\}\qquad\text{and}\qquad\{b_t,b_{t+1},a_t\}
\]
have probabilities $p(i,j)$ and $p(j,i)$, respectively. They share
the label of $a_tb_t$. The other random pair labels are those of
$a_{t+1}b_t$ and $a_tb_{t+1}$, and none of these three labels occurs at
another step since $\ell\ge3$. At a step with $\Pr_{\mathcal T}(E_t)=0$, the two
edge events have null intersection, giving $p(i,j)+p(j,i)\le1$.
\end{proof}

Taking $x_1=\cdots=x_\ell=i$ in (ii) gives $p(i,i)=0$, so (iii) also holds when $i=j$.

\subsection{Constructing the arc probabilities}\label{sec:probabilities}

For general $W$, pairs with equal vertex labels form a null set, so
$q_s\ge d$ almost everywhere says nothing about $g_{x,x,u}$. Instead
we use pairs with both labels in successively smaller sets containing
$x$. This gives the following analogue of Claim~\ref{cl:finite}.

\Needspace{10\baselineskip}
\begin{lemma}\label{lem:arcs}
Let $\ell\ge3$ and let $W$ be a Borel $3$-hypergraphon with $t(Z_\ell,W)=0$
and $q_s\ge d$ for almost every $s$. There is a Borel function
$F:\Omega^2\to[0,1]$ with the following properties.
\begin{enumerate}
\item For almost every $x\in\Omega$, we have $\int_\Omega F(x,y)\dd y\ge d$.
\item Writing $x_{\ell+1}=x_1$, we have
\begin{equation}\label{eq:cycle}
 \int_{\Omega^\ell}\prod_{t=1}^\ell F(x_t,x_{t+1})\dd\mathbf x=0.
\end{equation}
\item For almost every $(x,y)\in\Omega^2$, we have $F(x,y)+F(y,x)\le1$.
\end{enumerate}
\end{lemma}

In Section~\ref{sec:sample}, (i) controls outdegrees and (iii) excludes opposite arcs.
We apply (ii) to closed walks by giving repeated occurrences of a vertex independent labels.

Fix $W$ as in Lemma~\ref{lem:arcs}. We extend Claim~\ref{cl:finite} by matching dyadic
averages, then replacing vertices while preserving the conditions on incoming arcs.

\paragraph{Constructing the rows.}
Let $\mathcal D_j$ be the partition of $\Omega$ into dyadic intervals
of length $2^{-j}$, including left endpoints and excluding right
endpoints except for $1$. Write $\langle f\rangle_I=|I|^{-1}\int_I f$.

\begin{lemma}\label{lem:row-approx}
There is a Borel function $F:\Omega^2\to[0,1]$ with
$\int_\Omega F(x,y)\dd y\ge d$ for almost every $x$.
For each $j\ge0$ there is a countable measurable partition
$\mathcal P_j$ of $\Omega$ up to a null set with the following property.
For every $C\in\mathcal P_j$ and every measurable $S\subseteq C$ of
positive measure, a positive-measure set of $s=(a,b,u)\in S^2\times\Omega$
satisfies
\begin{equation}\label{eq:row-avg}
 \left|\langle g_s\rangle_I-\langle F(x,\cdot)\rangle_I\right|
 \le 2^{-j}
 \qquad (x\in C,\ I\in\mathcal D_0\cup\cdots\cup\mathcal D_j).
\end{equation}
\end{lemma}

\begin{proof}
The level-$j$ colour of $s$ records, for each $I$ in~\eqref{eq:row-avg},
the member of $\mathcal D_j$ containing $\langle g_s\rangle_I$.
These finite measurable colourings refine one another.
Call a colour available on $C$ if it occurs on a positive-measure
subset of $S^2\times\Omega$ for every measurable $S\subseteq C$
of positive measure.

Start with $\mathcal P_0=\{\Omega\}$ and the unique colour.
Let $C\in\mathcal P_{j-1}$ have an assigned available colour.
Every positive-measure subset of $C$ contains a positive-measure set
on which some refinement of this colour is available. Otherwise
we could exclude the finitely many refinements in turn, each time
passing to a positive-measure subset on which the next refinement
has measure zero. This would exclude the old colour.

From each $C\cap I$, $I\in\mathcal D_j$, successively remove such
sets, each of measure greater than half the supremum of the measures
of the remaining eligible sets.
Any positive remainder would contain an eligible set of measure
$\delta>0$, forcing each removal to have measure at least $\delta/2$.
The sets removed form $\mathcal P_j$ up to a null set. Assign each
an available refinement.

For almost every $x$, the part $C_j(x)$ containing $x$ exists at every level.
For each dyadic $I$, the colours of $C_j(x)$ from the level of $I$
onwards prescribe nested intervals of length $2^{-j}$ for
$\langle g_s\rangle_I$. Their closures have a unique common point
$m_x(I)$, measurable in $x$ as a limit of the left endpoints.
For this fixed $x$, availability lets us choose $s_j\in C_j(x)^2\times\Omega$
of the assigned colour with $q_{s_j}\ge d$.
Taking limits of the averages of $g_{s_j}$ gives $m_x(\Omega)\ge d$
and shows that $m_x(I)$ is the mean of the values on the two children
of $I$. Set $m_x(I)=0$ on the exceptional null set.

Let $F_j(x,y)=m_x(I)$ for $y\in I\in\mathcal D_j$.
For $k\ge j$, $F_k(x,\cdot)$ averages to $F_j(x,\cdot)$
on each level-$j$ interval, so
\[
 \|F_k-F_j\|_2^2=\|F_k\|_2^2-\|F_j\|_2^2.
\]
Thus $F_j$ is Cauchy in $L^2(\Omega^2)$ since the squared norms
increase to a limit at most one. By completeness of $L^2(\Omega^2)$,
the sequence converges to some $F\in L^2(\Omega^2)$. Since $0\le F_j\le1$,
we may take $F$ to be Borel with values in $[0,1]$. Averaging over any fixed $I$ is
continuous in $L^2$ by Cauchy--Schwarz, so
$\langle F(x,\cdot)\rangle_I=m_x(I)$ for almost every $x$,
simultaneously for all dyadic $I$ by countability.
Removing the exceptional points from the parts gives the row bound
and~\eqref{eq:row-avg} by availability.
\end{proof}

\paragraph{Replacing a vertex.}
Fix $F$ as in Lemma~\ref{lem:row-approx}. For an integer $h\ge1$,
a threshold $0\le p<1$ and targets $\mathbf y=(y_1,\ldots,y_h)$, let
\[
 U_{\mathbf y}(a,b)=
 \{u\in\Omega:g_{a,b,u}(y_t)>p\text{ for every }1\le t\le h\}.
\]
The same $u$ must work for all targets. The parameters $\mathbf z$ record the other labels.

\begin{lemma}\label{lem:two-vertices}
Let $m\ge0$ be an integer and let $E\subseteq\Omega^{1+h+m}$ be
a Borel set of positive measure such that $F(x,y_t)>p$ for every
$(x,\mathbf y,\mathbf z)\in E$ and every $t$.
Then a positive-measure set of $(a,b,\mathbf y,\mathbf z)$ satisfies
\[
 (a,\mathbf y,\mathbf z),(b,\mathbf y,\mathbf z)\in E
 \qquad\text{and}\qquad |U_{\mathbf y}(a,b)|>0.
\]
\end{lemma}

\begin{proof}
Choose $\eta>0$ with $p+3\eta<1$ so that the subset $E'$ of $E$
where $F(x,y_t)>p+3\eta$ for all $t$ has positive measure. Take
$0<\varepsilon<\min\{\eta,\eta^h/2\}$.
There is a dyadic box $X\times B$, with
$B=I_1\times\cdots\times I_h\times Z$, in which $E'$ has relative
measure greater than $1-\varepsilon$. Indeed, approximate $E'$ by
a finite union $D$ of disjoint dyadic boxes with
$|D\triangle E'|<\varepsilon|E'|/2$. Then $|D\setminus E'|<\varepsilon|D|$,
so one box has the required density.

By Fubini's theorem, a positive-measure set of $x\in X$ satisfies
$|E'_x\cap B|>(1-\varepsilon)|B|$, where $E'_x$ is the section at $x$.
For each such $x$, the inequality $F(x,y_t)>p+3\eta$ holds on more
than a $1-\varepsilon$ fraction of $I_t$. Hence
\[
 \langle F(x,\cdot)\rangle_{I_t}
 \ge (1-\varepsilon)(p+3\eta)>p+2\eta
 \qquad (1\le t\le h).
\]
Choose $j$ so that $2^{-j}<\eta$ and each $I_t$ has level at most $j$.
Some part of $\mathcal P_j$ meets the set of such $x$ in a set $S$
of positive measure. By~\eqref{eq:row-avg}, a positive-measure set
of $s=(a,b,u)\in S^2\times\Omega$ satisfies
$\langle g_s\rangle_{I_t}>p+\eta$ for every $t$.

For each such $s$, the set where $g_s>p$ occupies more than an
$\eta$ fraction of each $I_t$ since $g_s\le1$. The $y_t$ are
distinct coordinates, so $u\in U_{\mathbf y}(a,b)$ on more than
an $\eta^h$ fraction of $B$. Intersecting with $E'_a\cap E'_b$
leaves a fraction at least $\eta^h-2\varepsilon>0$.
Thus the set of successful $(a,b,u,\mathbf y,\mathbf z)$ has
positive measure. Integrating first over $u$ proves the lemma.
\end{proof}

\begin{lemma}\label{lem:several-vertices}
Under the hypotheses of Lemma~\ref{lem:two-vertices}, for every integer
$r\ge2$ there is a positive-measure set of choices of
$a_1,\ldots,a_r$, $(u_{ij})_{i<j}$, $\mathbf y$ and $\mathbf z$ such that
\begin{equation}\label{eq:several-vertices}
 \begin{aligned}
 (a_i,\mathbf y,\mathbf z)&\in E &&(1\le i\le r),\\
 g_{a_i,a_j,u_{ij}}(y_t)&>p &&(1\le i<j\le r,\ 1\le t\le h).
 \end{aligned}
\end{equation}
\end{lemma}

\begin{proof}
We choose the pair labels last. Let $A_r$ be the set of
$(a_1,\ldots,a_r,\mathbf y,\mathbf z)$ for which
\[
 (a_i,\mathbf y,\mathbf z)\in E\quad\text{for every }i,
 \qquad |U_{\mathbf y}(a_i,a_j)|>0\quad\text{for every }i<j.
\]
These sets are Borel since $(a,b,\mathbf y)\mapsto |U_{\mathbf y}(a,b)|$
is the integral of a Borel indicator over $u$.
We have $A_1=E$. If $|A_r|>0$, apply Lemma~\ref{lem:two-vertices}
to $A_r$ with source $a_r$, targets $\mathbf y$ and parameters
$(a_1,\ldots,a_{r-1},\mathbf z)$. Its hypothesis holds since
$(a_r,\mathbf y,\mathbf z)\in E$. The two membership conditions
in $A_r$ cover all pairs involving an old vertex. The lemma also
covers the pair of new vertices. Hence $|A_{r+1}|>0$.

For each point of $A_r$, the set of pair labels satisfying
\eqref{eq:several-vertices} has measure
$\prod_{i<j}|U_{\mathbf y}(a_i,a_j)|>0$. The result follows by Fubini's theorem.
\end{proof}

\begin{proof}[Proof of Lemma~\ref{lem:arcs}]
Take $F$ from Lemma~\ref{lem:row-approx}, giving (i). Read $i+1$ modulo $\ell$.

\parthead{The cycle integral.}
If~\eqref{eq:cycle} fails, then $F(x_i,x_{i+1})>0$ for all $i$
on a set of positive measure. Replace the $x_i$ in turn by pairs
$s_i=(a_i,b_i,u_i)$. At each position require its row, $F(x_i,\cdot)$
or $g_{s_i}$, to be positive at every vertex label of the next position.

Use these requirements as $E$ in Lemma~\ref{lem:several-vertices}
with $p=0$ and $r=2$. For source $x_i$ the targets are the one or two
vertex labels of the next position and all remaining coordinates
are parameters. The two membership conditions keep the preceding
row positive at both $a_i$ and $b_i$, while~\eqref{eq:several-vertices}
makes $g_{s_i}$ positive at every target. Thus the requirements
hold on a set of positive measure after each replacement.

After all replacements, condition on $s_1,\ldots,s_\ell$.
Each of the $2\ell$ required triples uses two further pair labels
and its own triple label. These sets of labels are disjoint since
the unordered pairs of consecutive positions are distinct for $\ell\ge3$.
Thus the conditional probability of $Z_\ell$ is
\[
 \prod_{i=1}^{\ell}g_{s_i}(a_{i+1})g_{s_i}(b_{i+1}).
\]
It is positive on a set of positive measure, contradicting $t(Z_\ell,W)=0$.
This proves (ii).

\parthead{Opposite arcs.}
If (iii) fails, by countability we may choose rational
$p,q\in(0,1)$ with $p+q>1$ such that
$E_0=\{(x,y):F(x,y)>p,\ F(y,x)>q\}$ has positive measure.
Apply Lemma~\ref{lem:several-vertices} first to $E_0$ with source $x$,
target $y$, threshold $p$ and $r=\ell$. We obtain a positive-measure
set $E_1$ of $(y,\mathbf a,\mathbf u)$, where $\mathbf a=(a_i)_i$
and $\mathbf u=(u_{ij})_{i<j}$, defined by
\[
 (a_i,y)\in E_0\quad\text{for every }i,\qquad
 g_{a_i,a_j,u_{ij}}(y)>p\quad\text{for every }i<j.
\]
Since $F$ and $g$ are Borel, so is $E_1$. Moreover, $F(y,a_i)>q$ for every $i$ on $E_1$.
Apply Lemma~\ref{lem:several-vertices} to $E_1$ with source $y$,
targets $\mathbf a$ and parameters $\mathbf u$, taking threshold $q$,
$h=r=\ell$ and $m=\binom{\ell}{2}$.
On a set of positive measure we now have
\[
 (b_s,\mathbf a,\mathbf u)\in E_1\quad\text{for every }s,\qquad
 g_{b_s,b_t,w_{st}}(a_i)>q\quad\text{for every }s<t\text{ and every }i.
\]
The same $\mathbf u$ works for all $b_s$, so
$g_{a_i,a_j,u_{ij}}(b_s)>p$ for every $i<j$ and every $s$.
Writing $u_i,w_i$ for the labels of $a_i a_{i+1},b_i b_{i+1}$, respectively,
we obtain
\begin{equation}\label{eq:opposite-pairs}
 g_{a_i,a_{i+1},u_i}(b_i)>p,\qquad
 g_{b_i,b_{i+1},w_i}(a_i)>q\qquad(1\le i\le\ell).
\end{equation}

Take $P_i=\{a_i,b_i\}$ for $Z_\ell$. Condition on the vertex labels and the
pair labels within each list. This determines~\eqref{eq:opposite-pairs} and leaves
all mixed pair labels and triple labels independent and uniform. The triples
$P_i\cup\{a_{i+1}\}$ and $P_i\cup\{b_{i+1}\}$ share the label of $a_i b_i$.
Whenever~\eqref{eq:opposite-pairs} holds, the union bound gives a joint probability of at least $p+q-1>0$.

The mixed pairs $a_i b_i,a_{i+1}b_i,a_i b_{i+1}$ occur at no other step
since $0,-1,1$ are distinct modulo $\ell$. The triple labels are also
distinct. Hence the steps are conditionally independent and
the conditional probability of $Z_\ell$ is at least $(p+q-1)^\ell$
on a set of positive measure, contradicting $t(Z_\ell,W)=0$.
\end{proof}

\Needspace{6\baselineskip}
\subsection{Sampling an oriented graph}\label{sec:sample}

\begin{lemma}[Chernoff bound]\label{lem:chernoff}
Let $X$ be a binomial random variable with mean $\mu>0$. For $0\le t\le\mu$,
we have $\Pr(X\le\mu-t)\le\exp(-t^2/(2\mu))$.
\end{lemma}

\begin{proof}[Proof of Theorem~\ref{thm:transfer}]
Choose $c<d<\gamma(Z_\ell)$ and take $W$ as in Section~\ref{sec:limit}
and $F$ as in Lemma~\ref{lem:arcs}. Set $F$ to zero on the symmetric
null set where $F(x,y)+F(y,x)>1$. This preserves the row bound by
Fubini's theorem and~\eqref{eq:cycle} by nonnegativity.

Give the vertices of $[M]$ independent uniform labels $x_1,\ldots,x_M$
in $\Omega$. Conditional on these labels, independently for each
unordered pair $\{i,j\}$ choose $i\to j$, $j\to i$ or neither with
respective probabilities $F(x_i,x_j)$, $F(x_j,x_i)$ and
$1-F(x_i,x_j)-F(x_j,x_i)$. This gives an oriented graph $D$.

\parthead{Excluding closed walks.}
Suppose a fixed cyclic list $i_1,\ldots,i_\ell$ traces a $W_\ell$ with
positive probability. Given the labels, its probability is at most that of any
required arc, even a repeated one. Hence on a set of positive measure
\[
 F(x_{i_t},x_{i_{t+1}})>0\qquad(1\le t\le\ell),\qquad i_{\ell+1}=i_1.
\]
Suppose $i$ occurs $r\ge2$ times. For fixed remaining labels
$\mathbf z$, let $S_{\mathbf z}$ be the set of values of $x_i$
satisfying all the inequalities. By Fubini's theorem,
$|S_{\mathbf z}|>0$ on a set of positive measure.
Give the $r$ occurrences of $i$ independent uniform labels.
Since the walk has no loops, each inequality involves at most one
new label. Hence all inequalities still hold if all $r$ labels
lie in $S_{\mathbf z}$. The new solution set therefore has measure
at least $\int |S_{\mathbf z}|^r\dd\mathbf z>0$.
Repeating this for each repeated index gives
$\prod_{t=1}^\ell F(y_t,y_{t+1})>0$ on a set of positive measure in
$\Omega^\ell$, where $y_{\ell+1}=y_1$. This contradicts~\eqref{eq:cycle}.
Since there are only finitely many lists, $D$ almost surely contains no $W_\ell$.

\parthead{The minimum outdegree.}
Fix $i$ and condition only on $x_i$. The events $i\to j$ are then
independent over $j\ne i$, each with probability
$p_i=\int_\Omega F(x_i,y)\dd y\ge d$ almost surely.
Thus $d_D^+(i)$ is conditionally binomial with mean
$\mu_i=(M-1)p_i$. For large $M$, we have
$\mu_i-cM\ge(d-c)M/2$, so Lemma~\ref{lem:chernoff} gives
\[
 \Pr(d_D^+(i)<cM\mid x_i)
 \le \exp\left(-\frac{(\mu_i-cM)^2}{2\mu_i}\right)
 \le e^{-(d-c)^2M/8}.
\]
Averaging over $x_i$ and summing over $i$ gives
$\Pr(\delta^+(D)<cM)\le M e^{-(d-c)^2M/8}=o(1)$, as required.
\end{proof}

\section{Closed walks in oriented graphs}\label{sec:cycles}

The directed $\phi(\ell)$-cycle from Section~\ref{sec:reduction}
attains equality in the following bound.

\begin{theorem}\label{thm:directed-cycles}
Let $\ell\ge4$ be an integer and let $k=\phi(\ell)$. Every nonempty oriented graph
$D$ containing no $W_\ell$ satisfies
\begin{equation}\label{eq:walk-bound}
 k\delta^+(D)\le |V(D)|.
\end{equation}
\end{theorem}

\begin{proof}
For $k=3$ we adapt the counting argument in the proof of~\cite[Fact~3.4]{CMNO}.
For $k\ge4$ we find short walks to a common root and concatenate
closed walks there as in~\cite[Section~4.1]{GJK}.

Among the nonempty induced subgraphs of a counterexample, choose $G$
maximising $d/n$, where $n=|V(G)|$ and $d=\delta^+(G)$.
Then $n<kd$. Keep exactly $d$ outgoing arcs at each vertex of $G$
to obtain an oriented graph $H$ with no $W_\ell$.
All walks, cycles and triangles below are directed.
Write $N(v),N^-(v)$ for the out- and inneighbourhoods of $v$,
$N(X)=\bigcup_{v\in X}N(v)$ and $e(X,Y)$ for the number of arcs
from $X$ to $Y$. We say that $v$ points to $X$ if $N(v)\cap X\ne\varnothing$.

\subsection{The case \texorpdfstring{$k=3$}{k = 3}}
Choose $z$ of maximum indegree $r\ge d$. Let $R=N^-(z)$ and $A=N(z)$.
Every $d$-set $S$ disjoint from $R$ has a two-step walk to $R$.
Otherwise $T=N(S)$ satisfies $N(T)\cap R=\varnothing$, giving
\[
 d^2=e(S,T)\le d|T|-e(T,S)=e(T,N(T)\setminus S)
 \le r(n-r-d)<r(2d-r)\le d^2.
\]
Here each $(s,t)\in S\times T$ supports at most one of $s\to t,t\to s$,
even if $S,T$ overlap. If $N(v)$ misses $R$, take $S=N(v)$ to reach $z$
from $v$ in four steps. In particular $z$ supports a $W_4$. If $z$ lies on
a triangle, sums of threes and fours give all lengths at least six.
Otherwise $N(A)$ misses $R$, so each $a\in A$ reaches $z$ in four steps
and points into $A$ since $n-r-d<d$. We may take any number of steps in $A$ before returning.

It remains to force a $W_5$. In its absence every $a\in A$ points to $R$,
since otherwise $z\to a$ followed by a four-step return gives a $W_5$.
Thus each $a$ returns in two steps. Let $B=N(A)$ and $C=N(B)$.
Then $C\cap A=N(C)\cap R=\varnothing$ by $3+2=4+1=5$.
Every $c\in C$ therefore points to $A$, whereas $B$ sends only to $C$.
Thus $B\cap C=\varnothing$, and a vertex in $A\cap B$ would have all
its outneighbours in $B\cap C$. The three disjoint sets $A,B,C$ each
have size at least $d$, a contradiction.

\Needspace{6\baselineskip}
\subsection{Short return walks for \texorpdfstring{$k\ge4$}{k at least 4}}
By repetition $H$ has no $W_m$ for any $m\mid\ell$. Take $m=6$ for
$k=4$ with $\ell$ even, $m=12$ for $k=5$, $m=60$ for $k=7$, and
$m=\ell$ otherwise. In each case $m\mid\ell$ and $\phi(m)=k$.
In particular $H$ has no directed triangle. The case $k=6$ is impossible
since $3,4\mid\ell$ implies $6\mid\ell$.

Let $B_i^+(v)$ consist of the vertices reachable from $v$ in at most $i$
steps, including $v$, and define $B_i^-(v)$ by reversing all arcs.
Let $q=1-d/n\in(1/2,1-1/k)$, using $nd\le\binom n2$.
For $X=B_i^+(v)$ the choice of $G$ gives
$\delta^+(H[X])\le\delta^+(G[X])\le d|X|/n$.
Some vertex of $X$ thus has at least $d-d|X|/n$ outneighbours outside $X$. Hence
\[
 |B_{i+1}^+(v)|\ge d+q|X|,\qquad |B_i^+(v)|\ge n-(n-1)q^i.
\]
For a given $t$, counting ordered pairs at distance at most $t$ gives a root
$z$ with $|B_t^-(z)|\ge |B_t^+(z)|$. If $|B_t^-(z)|>1+(n-1)q^s$,
in particular if $q^s+q^t<1$, then $|B_s^+(v)|+|B_t^-(z)|>n+1$ for every $v$.
The balls meet outside $z$, giving a walk from $v$ to $z$ of length between
one and $s+t$, even for $v=z$. Improving the bound on $|B_t^-(z)|$
can thus shorten the return walks without changing $z$.

Let $V_i,U_i$ be the sets at distance $i$ from and to $z$, respectively,
with $V_0=U_0=\{z\}$. An arc from $U_j$ to $U_h$ requires $h\ge j-1$.
A vertex has \emph{prefix $i$} if some walk from $z$ reaches it in exactly
$i$ steps. In $U_j$ this gives a closed walk of length $i+j$ at $z$.
We can add lengths at the same root by concatenation.

Any set with common prefix $i$ and return distances at most $m-i$ is acyclic.
Indeed, on an internal cycle take a vertex of return distance $j$ and follow
the cycle backwards for $m-i-j$ steps, going round as often as needed.
Take a prefix to this starting point, follow the cycle forwards for those
steps and return to $z$ in $j$ steps to obtain a $W_m$. A sink in a set
means a vertex with no outneighbour in that set.

\paragraph{A count for lengths six and twelve.}
For $k\in\{4,5\}$ let $A=V_1$, $B=V_2$, $C=V_3$, $b=|B|$.
Suppose $N(A)=B$, $N(B)\subseteq J\cup C$ with $J\subseteq B$ independent,
and $C=L\sqcup R$ with each vertex of $R$ pointing to $A$.
Write $j,h,g$ for the sizes of $J,L,R$. We claim that
\begin{equation}\label{eq:count}
 |N^-(v)\cap B|<2d-j-h\quad\text{for all }v\in L
 \qquad\Longrightarrow\qquad b+|C|\ge3d.
\end{equation}
We have $b\ge d$ since $N(A)=B$. A vertex of $J$ receives at most $b-j$ arcs
from $B$. If $v\in R$ points to $a\in A$, it receives none from $N(a)\subseteq B$
by triangle-freeness, hence at most $b-d$ from $B$. If $b+h+g<3d$, then
$g\le3d-b-h-1$. Counting arcs from $B$ into $J,L,R$ gives
\[
 \begin{aligned}
 bd&\le j(b-j)+h(2d-j-h-1)+(b-d)(3d-b-h-1)\\
   &=bd-h-x-\tfrac12\bigl((x+y)^2+(x-j)^2+(y+j)^2\bigr),
 \end{aligned}
\]
where $x=b-d\ge0$ and $y=h-d$. Thus $h=x=0$ and $x+y=0$, contrary to $d>0$.

\subsection{The case \texorpdfstring{$k=4$}{k = 4}}
Take $t=2$, $s=3$. Since $(3/4)^2+(3/4)^3<1$, all return distances are
at most five. Thus $A$ is acyclic and a sink in $A$ sends all $d$ arcs
to $B$, giving $b\ge d$. The two balls of radius two at $z$ each have
size at least $1+d+b>1+n/2$. They meet outside $z$, giving a $W_4$ at $z$
as shorter positive lengths are impossible. Let
$T=V(H)\setminus(A\cup U_1\cup U_2)$, so $z\in T$.
As $A$ misses $B_2^-(z)$, we have
$|T|=n-d-(|B_2^-(z)|-1)\le n-2d-b<2d-b\le d$.

\Needspace{6\baselineskip}
\paragraph{Length six.}
Here $A\subseteq U_3\cup U_4$ and $B\subseteq U_2\cup U_3\cup U_5$.
We first show that $X=U_5$ is empty. Set $Y=A\cap U_4$,
$Z=(U_4\cup X)\setminus A$ and $p=d-|Z|>0$, since $Z\subseteq T$.
We have $N(X)\subseteq Z\cup Y$ and $N(Y)\subseteq U_3\cup X$,
since prefix two excludes $U_4$. Write $x=|X|$, $y=|Y|$.
As $X\subseteq Z$, we have $e(X,Z)\le x(|Z|-x)+\binom x2$.
Also $Z$ and $U_3\setminus A$ are disjoint subsets of $T$, so
$|U_3|<d-y+p$. Thus $e(Y,X)\ge y(d-|U_3|)\ge y(y-p)$ and
\[
 xp+x^2/2\le xd-e(X,Z)=e(X,Y)\le xy-e(Y,X)\le y(x+p-y).
\]
If $x>0$, then $y>p$ by $e(X,Y)\le xy$. Rearranging gives
$x^2/2\le(x-y)(y-p)$, so $x>y$ and $x^2/2\le(x-y)y\le x^2/4$, impossible.

Now $B\subseteq U_2\cup U_3$. Let $v$ be a vertex with prefixes three and four.
The forbidden lengths $3$, $4+2$ and $3+3$ force $v\in U_1\cup U_4$, so $v\notin B$. Its outneighbours have prefixes
four and five, so avoid $U_2$ and $U_1$. They lie in $A\cup T$, and at
least one lies in $A$ since $|T|<d$.

We show that $A$ is independent. Suppose $S=N(A)\cap A\ne\varnothing$
and let $P=N(S)$, $Q=N(P)$. As $S$ has prefixes one and two, $P$ has
prefixes two and three, forcing $P\subseteq B\cap U_2$.
Every vertex of $Q$ has prefixes three and four, so lies outside $B$
and points to $A$.

Write $v\rightsquigarrow w$ if $v$ reaches $w$ in exactly three steps. This relation is oriented,
as loops and opposite arcs would give a $W_3$ or $W_6$. On any nonempty
set of size at most $2d$ its internal average outdegree is at most $(2d-1)/2<d$.

If $|S|>|T|$, then $|(A\cup T)\setminus S|<d$, so every vertex of $Q$
points to $S$. From any vertex of $P$ take one step into $Q$, then one to
some $s\in S$. All $d$ vertices of $N(s)$ lie in $P$, contradicting the
average bound on $P$ since $|P|\le b<2d$.

Otherwise $|S|+b-|P|\le |T|+b-d<d$ since $|P|\ge d$. As $N(A)=S\cup B$, every vertex
of $A$ points to $P$. No vertex of $Q$ can do so, as $3+1+2=6$.
Thus $Q$ misses $A\cup B$ and $|Q|\le n-d-b<2d$. Yet from any vertex of
$Q$ we can take one step into $A$, then one to some $w\in P$, and then
reach all $d$ vertices of $N(w)\subseteq Q$, again a contradiction.

Hence $N(A)=B$. A vertex in $A\cap U_4$ could send only to
$B\cap U_3\subseteq T$, so $A\subseteq U_3$. Prefix three now excludes
$z$ and $A$, giving $N(B)\subseteq B\cup C$.
Let $J=N(B)\cap B$ and let $L$ consist of the vertices of $C$ with
no arc to $A$. Then $J\cup L$ is independent. Indeed, all its vertices
have prefix three, so the head of an internal arc would also have prefix
four and would lie outside $B$ and point to $A$.
For $v\in L$, the sets $N(v)$ and $N^-(v)\cap B$ are disjoint by orientation
and both avoid $A\cup J\cup L$. Hence
$|N^-(v)\cap B|\le n-2d-j-h<2d-j-h$, where $j=|J|$, $h=|L|$.
By~\eqref{eq:count} with $R=C\setminus L$, we get $b+|C|\ge3d$,
contradicting $n<4d$ since $|A|=d$.

\paragraph{Odd multiples of three.}
Here $m=\ell\equiv3\pmod6$ and $m\ge9$. Length five at $z$ is impossible
by $9=4+5$, $15=3\cdot5$ and addition of copies of $12=3\cdot4$.
Likewise $15=2\cdot4+7$ and $21=3\cdot7$ exclude length seven
at $z$ for $m\ge15$. Thus $A\subseteq U_3\cup U_5$.
The acyclic set $A\cap U_5$ sends only to itself and $T$, so a sink
would have fewer than $d$ outneighbours. Hence $A\subseteq U_3$.
Now $U_5$ sends only to $T$, so is empty. Prefix two excludes $U_1,U_3$,
giving $N(A)=B$ and $B\subseteq U_2\cup U_4$.

\Needspace{6\baselineskip}
We claim that no vertex of $A$ has prefix four. For $m\ge15$ this follows
from $4+3=7$. For $m=9$ let $X$ consist of the vertices of $B$ with prefix five
and let $Y=N(X)$. Vertices of $X$ have prefixes $2,5,6$ (prepend
the $W_4$ at $z$ for $6$), so those of $Y$ have prefixes $3,6,7$.
Thus $N(Y)$ avoids $U_1,U_2$ by $8+1=7+2=9$.
Since $|T|<d$, each $y\in Y$ points to some $a_y\in A$.
Thus $y$ cannot have prefix five, as $5+1+3=9$, and $X\cap Y=\varnothing$.
Since $a_y$ has prefix four, its $d$ outneighbours in $B$ have prefix five and lie in $X$.
None points to $y$, by triangle-freeness. Thus
$d|X|=e(X,Y)\le (|X|-d)|Y|$. If $X\ne\varnothing$, then $d(|X|+|Y|)\le |X||Y|\le(|X|+|Y|)^2/4$,
contrary to $|X|+|Y|\le n<4d$.

Thus $X=\varnothing$, proving the claim since a vertex of $A$ with prefix four could send only to $X$.

By the claim, $C$ sends no arc to $A$. Each vertex of $U_4$ points to $A$ since
it sends only to $A\cup T$.
Hence $C\cap U_4=\varnothing$. An arc inside $B$ would end in $U_4$
(prefix three excludes $U_2$), again giving prefix four in $A$.

Let $B^*=B\cup\{z\}$, $D=V_4$ and write $b'=|B^*|$, $c=|C|$, $u=|D|$,
$M=d+b'+c+u\le n$. Since $N(B^*)\subseteq A\cup C$, counting arcs from $A$ and
$B^*$ gives $d(d+b')\le db'+b'c$. Thus $b'c\ge d^2$, so $b'+c\ge2d$ and $u<d$.
Now $N(C)\subseteq B^*\cup C\cup D$. If $C$ is independent, including its arcs gives
\[
 d(M-u)\le db'+b'c+cu,\qquad dM\le(d+c)(b'+u)\le M^2/4,
\]
impossible since $M<4d$.

As $C$ is acyclic by prefix three, extend an internal arc to a path ending
at a sink $v$ in $C$.
Then $v$ has prefixes three and four. Since $4+1=3+2=5$ and $C$ misses $U_4$,
we have $v\in U_3$. Thus $z$ has length seven, forcing $m=9$.
Now $v$ cannot point to $z$ by its return distance, or to $B$ since its target
would lie in $X$. Thus $N(v)\subseteq D$, contrary to $u<d$.

\subsection{The case \texorpdfstring{$k=5$}{k = 5}}
Here $m=12$. Take $t=3$, $s=4$. Since $(4/5)^3+(4/5)^4<1$, all return
distances are at most seven. A sink in the acyclic set $A$ gives $b\ge d$.
As $1/2<q<4/5$, we have $(1-q)(1+2q)>13/25$. Thus
\[
 |B_3^-(z)|\ge |B_3^+(z)|\ge d+q(2d+1)>13n/25+1/2>1+(n-1)(4/5)^3.
\]
Taking $s=3$ at the same root gives return distances at most six and
a positive length at most six at $z$. Only five is possible since $3,4,6$ divide $12$.
Thus $5+7=12$ excludes length seven at $z$.

Consequently $A\subseteq U_4$ and $B\subseteq U_3\cup U_6$.
Prefixes two and three exclude $z,A$, so $N(A)=B$ and $N(B)\subseteq B\cup C$.
A sink in the acyclic set $B$ gives $|C|\ge d$.
Thus $|B_3^-(z)|\ge|B_3^+(z)|\ge1+3d$. Since $A$ misses $B_3^-(z)$,
the set $E=(U_4\cup U_5\cup U_6)\setminus A$ has size at most $n-1-4d<d$.
Every vertex of $U_6$ would send only to $U_5\cup U_6\subseteq E$,
so $U_6$ is empty. Every vertex of $U_5$ sends only to $A\cup E$, so
points to $A$. Now $B\subseteq U_3$ is independent by $3+3=6$,
whence $N(B)=C$. By prefix three, $C=L\sqcup R$ with
$L=C\cap U_2$ and $R=C\cap U_5$.

To apply~\eqref{eq:count}, choose $v\in C$ maximising $p=|P|$, where $P=N^-(v)\cap B$.
If $p\le b-d$, then $bd\le(b-d)|C|$, giving
$d(b+|C|)\le b|C|\le(b+|C|)^2/4$, contrary to $b+|C|\le n-d<4d$.
Thus $b-p<d$, so $N(a)\cap P\ne\varnothing$ for every $a\in A$.
In particular each $a$ reaches $v$ in two steps.

An arc from $v$ or $D=N(v)$ to $a\in A$ would close a $W_3$ or $W_4$
at $a$, respectively. Since every vertex in $U_5$ points to $A$,
we have $v\in L$ and $D\cap(A\cup U_5)=\varnothing$.
Prefix four excludes $z,U_2,U_3$ by the forbidden lengths $4,6,7$ at $z$.
Thus $D$ misses $B\cup C$ and lies in $V_4$. Since $4+5\le12$, $D$ is acyclic. Take a sink $w$ in $D$.
An arc from $w$ to $P$ closes a triangle through $v$, and one to $L$ gives $4+1+2=7$ at $z$.
Thus $A,D,P,L,N(w)$ are pairwise disjoint, giving $p+|L|\le n-3d<2d$.
For $u\in L$ we have $|N^-(u)\cap B|\le p<2d-|L|$. As each $u\in R$ points to $A$,
\eqref{eq:count} with $J=\varnothing$ gives $b+|C|\ge3d$,
contrary to $n<5d$ since $|A|=|D|=d$.

\subsection{The case \texorpdfstring{$k\ge7$}{k at least 7}}
For each $t$ below, choose $z$ with $|B_t^-(z)|\ge |B_t^+(z)|$.
It suffices to exclude arcs $V_j\to V_i$ with $1\le i\le j<k$.
Indeed, $j+1\mid m$ excludes $V_j\to z$ for $1\le j\le k-2$.
Thus each of $V_1,\ldots,V_{k-1},V_k\cup\{z\}$ except the last would send
only to the next, giving $n\ge kd$ since $|V_1|=d$.

The head of an arc $V_j\to V_i$ has prefixes $i$ and $j+1$. If it lies in $U_w$,
we get lengths $a=i+w$ and $b=j+1+w$ at $z$, with $1\le b-a\le j$.

For $k=7$ take $m=60$, $t=4$ and $s=6$. As $(6/7)^4+(6/7)^6<1$,
we have $w\le10$ and $z$ has a positive length $r\le10$. Thus $r\in\{7,8,9\}$.
By concatenation no length at $z$ divides a positive $60-ur$ with $u\in\mathbb Z_{\ge0}$.
Deleting these divisors from $\{2,\ldots,15\}$ leaves
$\{7,14\}$, $\{8\}$ and $\{9,13\}$, respectively.
For $j\le3$, $a,b$ must lie in the same list, impossible since $b\le14$ and $b-a\le3$.
Hence $N(V_j)\subseteq V_{j+1}$ for $1\le j\le3$, so $|V_i|\ge d$
for $1\le i\le4$. Thus
$|B_4^-(z)|\ge |B_4^+(z)|\ge1+4d>1+(n-1)q^4$ by $4/7>(6/7)^4$.
Take $s=4$ at the same root. Then $w\le8$ and $r$ can be taken in $\{7,8\}$.
For $j\le6$ we get $b\le15$ and $b-a\le6$, impossible again.

For $k\ge8$ take $s=t=k-2$. Then $2q^t<2e^{-3/4}<1$, so $b\le3k-4$.
We have $m\ge(3k-4)^2$. For $k=8$, $420\mid m$. For $k\ge9$, the
pairwise coprime divisors $8$ and the three largest odd integers below $k$
give $m\ge8(k-2)(k-4)(k-6)\ge840(k/9)^3>9k^2$.
Since every positive integer below $k$ divides $m$, so does
$g=\gcd(a,b)\le b-a<k$. Choose $0\le v<a/g$ with $vb\equiv m\pmod a$.
As $vb<ab\le m$, concatenating $v$ walks of length $b$ and $(m-vb)/a$
of length $a$ at $z$ gives a $W_m$.
\end{proof}

\Needspace{11\baselineskip}
\section{The case of \texorpdfstring{$Z_3$}{Z3}}\label{sec:remarks}

Theorem~\ref{thm:transfer} also applies to $Z_3$. Since a $W_3$ in an oriented graph
is a directed triangle, the following result takes the place of
Theorem~\ref{thm:directed-cycles}.

\begin{theorem}[Hladk\'y, Kr\'al' and Norin~{\cite[Theorem~1.2]{HKN}}]\label{thm:directed-triangle}
Every oriented graph $D$ on $n\ge1$ vertices with $\delta^+(D)\ge0.3465n$ contains a directed triangle.
\end{theorem}

\begin{corollary}\label{cor:three}
We have $1/4\le\gamma(Z_3)\le0.3465$.
\end{corollary}
\begin{proof}
The lower bound follows from Proposition~\ref{prop:construction} since
$\phi(3)=4$. If $\gamma(Z_3)>0.3465$, Theorem~\ref{thm:transfer}
with $c=0.3465$ gives an oriented graph $D$ with
$\delta^+(D)\ge0.3465|V(D)|$ and no $W_3$.
This contradicts Theorem~\ref{thm:directed-triangle}.
\end{proof}

Together, Theorem~\ref{thm:main} and Corollary~\ref{cor:three} give $\gamma(Z_\ell)<1/2$ for every
$\ell\ge3$. This answers the question of Piga and Sch\"ulke~\cite[Section~4]{PS} in the negative. The exact value of
$\gamma(Z_3)$ remains open~\cite[Problem~4.2]{PS}.

\section*{Declaration of generative AI use}

ChatGPT 6.3 Astra generated the main ideas of the proof and assisted with drafting and revising the manuscript. We simplified the arguments through discussions with ChatGPT and then refined them ourselves.
We have independently checked all proofs and take full responsibility for this paper.

\end{document}